\documentclass[12pt]{article}
\usepackage[utf8]{inputenc}
\usepackage[T1]{fontenc}
\usepackage[english]{babel}
\usepackage{amssymb,amsmath,amsfonts,amsthm,amscd,latexsym,indentfirst,verbatim}
\usepackage{geometry}
\theoremstyle{plain}
\newtheorem{theorem}{Theorem}[section]
\newtheorem{lemma}[theorem]{Lemma}
\newtheorem{proposition}[theorem]{Proposition}
\newtheorem{corollary}[theorem]{Corollary}
\theoremstyle{definition}
\newtheorem{definition}[theorem]{Definition}

\theoremstyle{remark}

\DeclareMathOperator{\GKdim}{GKdim}
\DeclareMathOperator{\Span}{Span}
\DeclareMathOperator{\sgn}{sgn}
\newcommand{\pair}[2]{\langle #1,#2\rangle}

\begin{document}
\sloppy

\begin{flushright}
MSC (2020): 16N40, 16P90
\end{flushright}

\begin{center}
{\Large Two-generated algebras of Gelfand--Kirillov dimension two:\ a~nil algebra and an algebra without maximal nilpotent ideals}

\smallskip

Vsevolod Gubarev
\end{center}

\begin{abstract}
Two graded algebras of Gelfand--Kirillov dimension~2 are constructed, each generated by two elements.
The monomial algebra~$A$ satisfies $\gamma_A(m)=m^2+O(m^{3/2})$, and the radical $P(A)=J(A)=(x)$ is locally nilpotent but not nilpotent.
The sum $W(A)$ of all nilpotent two-sided ideals of~$A$ is not nilpotent and satisfies $W(A)=P(A)^2\subsetneq P(A)$. The algebra~$A$ has no maximal nilpotent ideals.
The algebra~$B$ is an infinite-dimensional nil algebra.
The construction of~$B$ is more explicit than the construction given by Zheng in October~2026.
\end{abstract}

\section{Introduction}
Problem~2.69 posed by L'vov in the Dniester Notebook~\cite[p.~37]{Dniester} asks whether every finitely generated algebra of finite Gelfand--Kirillov dimension has a largest nilpotent ideal. Bell, Small and Smoktunowicz~\cite[Section~6]{BSS} constructed an algebra of Gelfand--Kirillov dimension at most~6 without maximal nilpotent ideals.

For a finitely generated algebra with a non-nilpotent prime radical, the lower bound of~2 for the Gelfand--Kirillov dimension follows from Bergman's gap theorem, the Small--Stafford--Warfield theorem, and the Braun--Kemer--Razmyslov theorem.
Beidar~\cite{Beidar81} constructed a finitely generated prime algebra with a non-nil Jacobson radical. Over every countable field, Bell~\cite{Bell03} constructed a finitely generated prime algebra of Gelfand--Kirillov dimension~3 with a non-nil Jacobson radical.

Zelmanov~\cite{Zelmanov79} constructed a prime monomial ring with a nonzero locally nilpotent ideal. Vishne~\cite{Vishne} constructed a primitive monomial algebra of Gelfand--Kirillov dimension~2. Smoktunowicz and Vishne~\cite{SV06} constructed a prime monomial algebra of quadratic growth with a nonzero locally nilpotent Jacobson radical. Prime algebras of quadratic growth were also studied in~\cite{BS08,BS10}. The local nilpotence of the Jacobson radical of every affine monomial algebra was proved in~\cite{JespersP91,BeidarFong98}. A description of the nil radical in terms of admissible words was given in~\cite{BelovGateva96}.

Krempa and Okni\'nski~\cite{KO12} constructed an affine monomial algebra~$C$ of exponential growth with a non-nilpotent radical $W(C) = P(C) = J(C)$. Further examples where the sum of all nilpotent ideals is properly contained in the prime radical were given in~\cite{CLP10}. Theorem~\ref{thm:radical} combines quadratic growth with the relation $W(A) = P(A)^2 \subsetneq P(A)$ and the absence of maximal nilpotent ideals.

Further examples of radical algebras of Gelfand--Kirillov dimension~2 were given in~\cite{Smok07,SB13,SY13}. Constructions of sums of locally nilpotent subalgebras were studied in~\cite{DH04}.

The second construction is related to Kurosh's problem of~1941 on the finite dimensionality of finitely generated algebraic algebras. In~1964, Golod~\cite{Golod64} constructed finitely generated infinite-dimensional nil algebras of exponential growth.
The existence of a finitely generated infinite-dimensional nil algebra of polynomial growth remained an open question until~2007, when Lenagan and \mbox{Smoktunowicz}~\cite{LS07} constructed an example of Gelfand--Kirillov dimension at most~20 over every countable field.
In~2012, Lenagan, Smoktunowicz and Young~\cite{LSY12} lowered the upper bound for the Gelfand--Kirillov dimension to~3 over countable fields.

In~2013, Smoktunowicz and Young~\cite{SY13} constructed, over every countable algebraically closed field, a two-generated infinite-dimensional algebra of quadratic growth whose Jacobson radical coincides with the whole algebra; the nil property of this algebra was not established in~\cite{SY13}.
In~2025, Greenfeld~\cite{Greenfeld25} constructed finitely generated nil algebras of Gelfand--Kirillov dimension~$\alpha$ over every countable field for every real number $\alpha\geq6$.

By Bergman's gap theorem and the Small--Stafford--Warfield theorem, every finitely generated algebra of Gelfand--Kirillov dimension less than~2 satisfies a polynomial identity.
For a finitely generated nil algebra~$C$ with $\GKdim C < 2$, the Braun--Kemer--Razmyslov theorem implies that $J(C) = C$ is nilpotent. Hence~$C$ is finite-dimensional.

Zheng~\cite[Theorem~1.1]{Zheng} constructed a two-generated infinite-dimensional graded nil algebra of Gelfand--Kirillov dimension~2 over an arbitrary field.
Another construction of such an algebra is given in~\S\ref{sec:nil}.
A single recursively defined sequence of homogeneous polynomials determines the ideal of defining relations.
As in~\cite[Sections~3, 4]{Zheng}, the proof that the algebra is nil uses a matrix representation of the free algebra.

The algebras $A$ and $B$ were constructed with the help of Aristotle (Harmonic), Reaslab and ChatGPT.

\section{Preliminaries}
All algebras are associative and not necessarily unital.
Let $F$ be an arbitrary field and put $\Sigma=\{x,y\}$.
Let $T=F\langle x,y\rangle$ be the free unital associative algebra over the field~$F$ and let~$T_+$ be the ideal of associative polynomials with zero constant term.
For every natural number $n\geq0$, denote by $\mathcal W_n$ the set of words of length~$n$ in the alphabet~$\Sigma$.
Denote the length of a~word~$w$ by~$|w|$.
Put $\mathcal W_0=\{1\}$, $\mathcal W=\bigcup_{n\geq0}\mathcal W_n$, and~$T_n=\Span\mathcal W_n$. Then $T=\bigoplus_{n\geq0}T_n$, $T_+=\bigoplus_{n\geq1}T_n$, and~$T_{\leq m}=\bigoplus_{n=1}^m T_n$ for every $m\geq1$.

Let $C \neq (0)$ be a finitely generated algebra over~$F$. Fix a finite set of generators of~$C$, including the identity if~$C$ is unital.
For every natural number $m \geq 1$, let $C_{\leq m}$ be the span of all nonempty products of at most~$m$ generators and put $\gamma_C(m)=\dim C_{\leq m}$.
The Gelfand--Kirillov dimension of~$C$ is defined by
\begin{equation}\label{eq:commonGK}
\GKdim C=\limsup_{m\to\infty}\frac{\ln\gamma_C(m)}{\ln m}.
\end{equation}
The right-hand side of~\eqref{eq:commonGK} is independent of the choice of generators.
For a quotient $C$ of~$T_+$ by a homogeneous ideal, take the images of~$x$ and~$y$ as generators.
Then $C_{\leq m}$ is the image of~$T_{\leq m}$ in~$C$.

For an algebra~$C$, let $P(C)$ and~$J(C)$ denote the prime radical and the Jacobson radical, respectively, and let $W(C)$ denote the sum of all nilpotent two-sided ideals.
Let $(z)$ denote the two-sided ideal generated by an element ${z \in C}$.

\section{An algebra without maximal nilpotent ideals}
\begin{theorem}\label{thm:radical}
For every field~$F$ there exists a graded algebra~$A$ over~$F$ generated by two homogeneous elements $x,y$ of degree~1 and satisfying the following conditions.

a) For every natural number $m \geq 1$,
\begin{equation}\label{eq:growth}
m(m + 3)/2 \leq \dim A_{\leq m} \leq m^2 + 1.
\end{equation}
For all sufficiently large $m$, $\dim A_{\leq m} = m^2 + O(m^{3/2})$.

b) The radical $P(A) = J(A) = (x)$ is locally nilpotent but not nilpotent.

c) $x^2 = 0$, $A/P(A) \cong tF[t]$, and the ideal $W(A) = P(A)^2$ is not nilpotent and is properly contained in~$P(A)$.

d) The algebra~$A$ has no maximal nilpotent two-sided ideals and is not a nil algebra. 
\end{theorem}

\begin{definition}
Put $D = \{2^k \mid k = 1,2,\ldots\}$ and~$w_d = (y^{d - 1}x)^d y^{d - 1}$ for $d \in D$.
A~nonempty word occurring as a subword of~$w_d$ for at least one~$d \in D$ is called \textit{admissible}.
Let $A$ be the quotient of~$T_+$ by the two-sided ideal
generated by all nonempty inadmissible words.
\end{definition}

The admissible words form a basis of~$A$, and the grading is given by word length.
Since~$D$ is unbounded above, every word containing at most one occurrence of~$x$ is admissible.
Every admissible word containing at least two occurrences of~$x$ can be written uniquely in the form
\begin{equation}\label{eq:wordcriterion}
y^ux(y^{d - 1}x)^{j - 1}y^v,
\quad d \in D,\quad 2 \leq j \leq d,\quad 0 \leq u,v < d.
\end{equation}
Conversely, the word~\eqref{eq:wordcriterion} is a subword of~$w_d$.

For each $d \in D$, consider the ideal $I_d = (xy^{d - 1}x)$ of~$A$.
A basis of~$I_d$ consists of the words of the form~\eqref{eq:wordcriterion} for the given value of~$d$.
For every $r \geq 1$, a basis of~$I_d^r$ consists of the words of the form~\eqref{eq:wordcriterion} satisfying $2r \leq j \leq d$.
Indeed, a nonzero product of~$r$ basic words of~$I_d$ contains at least~$2r$ occurrences of~$x$.
Conversely, let $w$ be a word of the form~\eqref{eq:wordcriterion} with $j\geq 2r$.
Splitting the word after the occurrences of~$x$ numbered $2,4,\ldots,2(r-1)$ gives a factorization of $w$ into $r$ words from~$I_d$.
For fixed~$d,j$ there are~$d^2$ words of the form~\eqref{eq:wordcriterion}. Hence
\begin{equation}\label{eq:Ik}
\dim I_d^r = \max\{d - 2r + 1,0\}d^2,
\quad I_d^{d/2} \neq (0),\quad I_d^{d/2 + 1} = (0).
\end{equation}
For distinct $d,e \in D$, $I_dI_e = (0)$
since all gaps between consecutive occurrences of~$x$ in an admissible word have the same length.

\begin{proposition}\label{prop:structure}
Let $L = (x)$. Then
$$
P(A) = J(A) = L,\quad W(A) = L^2 = \bigoplus_{d \in D}I_d,
\quad A/L \cong tF[t].
$$
The ideal $L$ is locally nilpotent but not nilpotent. The ideal $W(A)$ is also not nilpotent, and $W(A) \subsetneq L$. Moreover, $x^2 = 0$ and~$A$ has no maximal nilpotent two-sided ideals.
\end{proposition}

\begin{proof}
The admissible words containing~$x$ form a basis of~$L$.
The admissible words containing at least two occurrences of~$x$ form a basis of~$L^2$.
Note that the word~\eqref{eq:wordcriterion} is the product $(y^ux)((y^{d - 1}x)^{j - 1}y^v)$. Hence $L^2 = \bigoplus_{d \in D}I_d$. The word $x^2$ is inadmissible. The cosets $y^r + L$, $r \geq 1$, form a basis of $A/L \cong tF[t]$, so $L$ is a prime ideal. For every prime ideal~$Q$, the inclusion $I_d \subseteq Q$ holds for all $d \in D$ since $I_d$ is nilpotent. Thus $L^2 \subseteq Q$, whence $L \subseteq Q$ by the primeness of~$Q$. Consequently, $P(A) = L$.

Let $n \geq 1$.
A nonzero product of $n + 1$ basic words from~$L \cap A_{\leq n}$ would have length at most~$n(n + 1)$ and would contain $j \geq n + 1$ occurrences of~$x$.
By~\eqref{eq:wordcriterion}, $d \geq j$, so the length of the product would be at least $d(j - 1) + 1 \geq n(n + 1) + 1$, a contradiction.
Thus $(L \cap A_{\leq n})^{n + 1} = (0)$, and~$L$ is locally nilpotent.
For every $d \in D$, formula~\eqref{eq:Ik} gives $I_d^{d/2} \neq (0)$. Hence neither
$L$ nor $L^2$ is nilpotent.
The relations $P(A) \subseteq J(A)$ and~$J(A/L) = J(tF[t]) = (0)$ imply $J(A) = L$.

Since the ideals $I_d$ are nilpotent, $L^2 \subseteq W(A)$.
Let $f \in L \setminus L^2$.
Among the words containing exactly one occurrence of~$x$ and appearing in~$f$ with nonzero coefficients, choose a word~$u$ of maximal length~$\ell$.
Denote the coefficient of~$u$ by~$c$.
For any $h \geq 2$, choose $d \in D$ such that $d \geq h$ and~$d > \ell$, and put $w = uy^{d-\ell}$.
By~\eqref{eq:wordcriterion}, the word~$w^h$ is admissible.

In the expansion of $(fy^{d-\ell})^h$, the word~$w^h$ can arise only from products with exactly one occurrence of~$x$ in each factor, since $f \in L$ and~$w^h$ contains exactly $h$ occurrences of~$x$.
By the choice of~$\ell$, each factor has length at most~$d$.
Since $|w^h| = hd$, all factors have length~$d$ and hence are equal to~$w$.
The coefficient of~$w^h$ is $c^h \ne 0$, whence $(f)^h \ne (0)$.

Thus the ideal $(f)$ is not nilpotent.
Every nilpotent ideal is contained in~$P(A) = L$ and hence in~$L^2$.
Therefore $W(A) = L^2 \subsetneq L$ since $x \notin L^2$.

If $N$ is a maximal nilpotent ideal, then $N + I_d = N$ for every $d \in D$ since the sum of two nilpotent ideals is nilpotent.
Then $L^2 \subseteq N$, a contradiction.
\end{proof}

\begin{corollary}\label{cor:nonpi}
The algebra $A$ satisfies no polynomial identity.
\end{corollary}

\begin{proof}
The algebra~$A$ is finitely generated, and by Proposition~\ref{prop:structure} the radical $J(A)$ is not nilpotent. The assertion follows from the Braun--Kemer--Razmyslov theorem.
\end{proof}

\begin{proof}[\it Proof of Theorem~\ref{thm:radical}]
Let $h(t)$ be the number of admissible words of length $t \geq 1$.
Among the admissible words of length~$t$, exactly $t + 1$ contain at most one occurrence of~$x$, giving the lower bound in~\eqref{eq:growth}.

Let $t \geq 2$.
If the second occurrence of~$x$ in the word~\eqref{eq:wordcriterion} is preceded by $r$ letters, then $2 \leq r < t$ and~$r = d + u$.
For each $r$ in the range $2 \leq r < t$, the number~$d$ is uniquely determined by the conditions $d \in D$ and $d \leq r < 2d$.
The relations
$$
u = r - d,\quad t - r - 1 = d(j - 2) + v,\quad 0 \leq v < d
$$
uniquely determine $u,j,v$.
The condition $j \leq d$ is equivalent to $t \leq d^2 + u$.

Denote by $\delta(t)$ the number of natural numbers $r$ such that $2 \leq r < t$ and~$d^2 + u < t$.
Then $h(t) = 2t - 1 - \delta(t)$.
The inequalities $r^2/4 < d^2 + u \leq r^2$ imply $\sqrt t - 2 \leq \delta(t) < 2\sqrt t$.
Since $h(1) = 2$,
$$
\gamma_A(m) = m^2 + 1 - \sum_{t = 2}^m \delta(t)
 = m^2 + O(m^{3/2}).
$$
The inequality $\delta(t) \geq 0$ gives the upper bound in~\eqref{eq:growth}.

\newpage

The assertions on the radicals and nilpotent ideals were proved in Proposition~\ref{prop:structure}. All powers of $y$ are nonzero, so $A$ is not a nil algebra.
\end{proof}

\begin{corollary}\label{cor:optimal}
For finitely generated algebras with a non-nilpotent prime radical, the least possible Gelfand--Kirillov dimension is~2 and the least possible number of generators is~2. Both bounds are attained simultaneously over every field.
\end{corollary}

\begin{proof}
Let $C$ be a finitely generated algebra such that $\GKdim C < 2$.
By Bergman's gap theorem, the algebra~$C$ is finite-dimensional or has Gelfand--Kirillov dimension~1.
In the first case the prime radical~$P(C)$ is nilpotent.
In the second case the algebra~$C$ satisfies a polynomial identity by the Small--Stafford--Warfield theorem. Then $J(C)$ is nilpotent by the Braun--Kemer--Razmyslov theorem. Since $P(C) \subseteq J(C)$, the radical~$P(C)$ is nilpotent.

By Theorem~\ref{thm:radical}, both bounds are attained.
\end{proof}

\section{Construction of a nil algebra}\label{sec:nil}

Define a bilinear form on~$T$ by $\pair{u}{v} = \delta_{u,v}$ for words $u,v \in \mathcal W$.
For $u,v \in \mathcal W$, define a linear operator $\partial_{u,v}\colon T \to T$ by
\begin{equation}\label{eq:pairing}
\partial_{u,v}h = \sum_{w \in \mathcal W}\pair{h}{uwv}w,
\quad \pair{\partial_{u,v}h}{g} = \pair{h}{ugv},
\quad h,g \in T.
\end{equation}
For homogeneous polynomials $P,Q,R \in T$ with $|u| \leq \deg P$ and~$|v| \leq \deg R$,
\begin{equation}\label{eq:cut}
\partial_{u,v}(PQR) = (\partial_{u,1}P)Q(\partial_{1,v}R).
\end{equation}

\begin{definition}\label{def:direct}
Put $X_0 = x$, $Y_0 = y$, $L_0 = 1$. For each $i \geq 1$, define
\begin{gather}
N_i = 2^{iL_{i-1}},\quad
a_i = X_{i-1}^{N_i},\quad
b_i = Y_{i-1}^{N_i},\quad
c_{ij} = a_i^j b_i^{4^i - j},\quad 1 \leq j \leq 4^i, \nonumber\\
P_i = \sum_{\pi \in S_{4^i}}\sgn(\pi)c_{i,\pi(1)}\ldots c_{i,\pi(4^i)},\quad
X_i = P_i a_i,\quad Y_i = P_i b_i. \label{eq:alternation}
\end{gather}
Then $X_i,Y_i \in T_{L_i}$, where $L_i = (16^i + 1)N_i L_{i-1}$. Put
$$
\mathcal E = \Span\{\partial_{u,v}X_i \mid i \geq 0,\ u,v \in \mathcal W\},
\quad I = \mathcal E^\perp \cap T_+,\quad B = T_+/I.
$$
\end{definition}

The subspace $\mathcal E$ is homogeneous and invariant under all the operators $\partial_{u,v}$ since $\partial_{u,v}\partial_{p,q} = \partial_{pu,vq}$ for any words $u,v,p,q \in \mathcal W$.
By~\eqref{eq:pairing}, $I$ is a homogeneous two-sided ideal of~$T$. Since $x \in \mathcal E$, $x \notin I$.
The form is nondegenerate on each homogeneous component~$T_m$. Hence
\begin{equation}\label{eq:dual}
\gamma_B(M) = \sum_{m = 1}^M \dim(\mathcal E \cap T_m)
 = \dim(\mathcal E \cap T_{\leq M}),\quad M \geq 1.
\end{equation}

Induction on~$i$ shows that $X_i,Y_i$ are nonzero and that all words occurring with nonzero coefficients in~$X_i$ and~$Y_i$ end in~$x$ and~$y$, respectively.
For $i = 0$, $X_0 = x$ and $Y_0 = y$.
Let $i \geq 1$ and suppose that the assertion holds for $i - 1$.

For $Z_1,\ldots,Z_k \in \{X_{i-1},Y_{i-1}\}$ and~$w_1,\ldots,w_k \in \mathcal W_{L_{i-1}}$, where $k \geq 1$,
\begin{equation}\label{eq:word-product}
\pair{Z_1\ldots Z_k}{w_1\ldots w_k}
 = \pair{Z_1}{w_1}\ldots\pair{Z_k}{w_k}.
\end{equation}
Every product $Z_1\ldots Z_k$ is nonzero.
If the left-hand side of~\eqref{eq:word-product} is nonzero, the last letter of the word~$w_j$ determines $Z_j$ for each $1 \leq j \leq k$.
Thus distinct products in~$X_{i-1},Y_{i-1}$ have no words with nonzero coefficients in common and are linearly independent.

The products $c_{ij}$ are pairwise distinct. Each product consists of exactly~$4^i N_i$ factors from~$\{X_{i-1},Y_{i-1}\}$.
Hence distinct permutations in~\eqref{eq:alternation} give distinct products, and $P_i \neq 0$.
The assertion follows from the equalities $X_i = P_i a_i$ and $Y_i = P_i b_i$.

\begin{lemma}\label{lem:products}
For every $i \geq 1$,
$$
\mathcal E = \Span\{\partial_{u,v}X_j \mid j > i,\ u,v \in \mathcal W\},
\quad \gamma_B(2N_i L_{i-1}) \geq N_i^2.
$$
\end{lemma}

\begin{proof}
Let $U = X_{i-1}$ and~$V = Y_{i-1}$, and let $p,q\in \mathbb{N}$ be such that $0 \leq p,q \leq N_i$.
Write the term in the expansion of $X_i$ corresponding to the identity permutation as $A U^p V^q C$, where
$$
A = U^{N_i - p},\quad C = V^{(4^i - 1)N_i - q} c_{i2}\ldots c_{i,4^i}a_i.
$$
Choose words $u \in \mathcal W_{\deg A}$ and~$v \in \mathcal W_{\deg C}$ such that $\pair{A}{u} \ne 0$ and~$\pair{C}{v} \ne 0$.
By~\eqref{eq:word-product}, the word~$v$ uniquely determines the sequence of factors from~$\{U,V\}$ in~$C$.
Thus in the product $c_{i,\pi(1)}\ldots c_{i,\pi(4^i)}a_i$ a word ending in~$v$ can have a nonzero coefficient only if $\pi(j) = j$ for $2 \leq j \leq 4^i$. Hence $\pi(1) = 1$. By~\eqref{eq:cut},
\begin{equation}\label{eq:extract}
\partial_{u,v}X_i = \pair{A}{u}\pair{C}{v}U^p V^q,\quad
\pair{A}{u}\pair{C}{v} \ne 0.
\end{equation}
For $p = 1$, $q = 0$ and any words $s,t \in \mathcal W$, formula~\eqref{eq:extract} gives $\partial_{s,t}X_{i-1} \in F\partial_{us,tv}X_i$.
Successive applications of~\eqref{eq:extract} for indices from~1 to~$i + 1$ give the required description of~$\mathcal E$.
For $1 \leq p,q \leq N_i$, the space~$\mathcal E \cap T_{\leq 2N_i L_{i-1}}$ contains the $N_i^2$ linearly independent products $U^p V^q$. The bound for~$\gamma_B$ follows from~\eqref{eq:dual}.
\end{proof}

\begin{lemma}\label{lem:matrix}
Let $f \in T_{\leq i}$, where $i \geq 1$, and let~$z$ be an indeterminate.
There exists a~homomorphism of unital algebras $\rho_f\colon T \to M_{2^i - 1}(F[z])$ such that
\begin{equation}\label{eq:rho}
(\rho_f(h))_{1,1} = \sum_{q \geq 0}\pair{h}{f^q}z^q,
\quad h \in T,\quad f^0 = 1.
\end{equation}
\end{lemma}

\begin{proof}
Index the rows and columns by the words of length less than~$i$ in the same order, starting with the empty word~1.
Define $\rho_f$ on the generators by
$$
(\rho_f(c))_{u,v} = \delta_{uc,v} + z\pair{f}{uc}\delta_{1,v},
\quad c \in \Sigma,\quad u,v \in \mathcal W,\quad |u|,|v| < i.
$$
Let $w = c_1\ldots c_n$ and~$c_1,\ldots,c_n \in \Sigma$, where $n \geq 1$.
To compute $(\rho_f(w))_{1,1}$, consider only sequences of indices $u_0,\ldots,u_n \in \mathcal W$ such that $|u_j| < i$ for $0 \leq j \leq n$, $u_0 = u_n = 1$ and, for each $1 \leq j \leq n$, either $u_j = u_{j-1}c_j$ or $u_j = 1$.

Let $s < t$ be consecutive elements of the set $\{j \mid 0 \leq j \leq n,\ u_j = 1\}$.
Then $u_j = c_{s+1}\ldots c_j$ for $s < j < t$ and
$$
\prod_{j = s+1}^t (\rho_f(c_j))_{u_{j-1},u_j}
 = z\pair{f}{c_{s+1}\ldots c_t},\quad 1 \leq t-s \leq i.
$$
The positions $j \geq 1$ with $u_j = 1$ determine a factorization of the word~$w$ into nonempty words of length at most~$i$.
Conversely, each such factorization uniquely determines the sequence of indices. Hence
$$
(\rho_f(w))_{1,1}
 = \sum_{q \geq 1} z^q
 \sum_{\substack{w = w_1\ldots w_q\\1 \leq |w_j| \leq i}}
 \prod_{j = 1}^q \pair{f}{w_j}
 = \sum_{q \geq 1}\pair{w}{f^q}z^q.
$$
For the empty word, equality~\eqref{eq:rho} follows from $f \in T_+$ and~$(\rho_f(1))_{1,1} = 1$. For an arbitrary $h \in T$, the equality follows by linearity.
\end{proof}

\begin{proposition}\label{prop:nil}
For every $f \in T_{\leq i}$, where $i \geq 1$, the relation $f^{2L_i} \in I$ holds.
\end{proposition}

\begin{proof}
Let $\rho_f$ be the homomorphism from Lemma~\ref{lem:matrix}.
Express each matrix $\rho_f(c_{ij})$, $1 \leq j \leq 4^i$, as a linear combination of matrix units over the ring~$F[z]$.
Since $4^i > (2^i - 1)^2$, among any~$4^i$ matrix units at least two are equal.
For each fixed choice of matrix units, interchanging the indices of two equal units leaves the matrix product unchanged and reverses the sign of the permutation. Thus the terms in the expansion of~$\rho_f(P_i)$ cancel in pairs.
By multilinearity, $\rho_f(P_i) = 0$, whence $\rho_f(X_i) = \rho_f(Y_i) = 0$.

Let $h = \partial_{u,v}X_j \ne 0$, where $u,v \in \mathcal W$ and~$j \geq 0$.
If $\deg h < 2L_i$, then $\pair{h}{f^{2L_i}} = 0$ since $f$ has zero constant term.
Suppose that $\deg h = L_j - |u| - |v| \geq 2L_i$.
Then $j > i$ and~$X_j$ is a linear combination of products in~$X_i,Y_i$.
Put $a = \lceil |u|/L_i \rceil$.
Write each product as $PQR$, where $P$ is the product of the first $a$ factors, $Q$ is the factor in position $a + 1$, and~$R$ is the product of the remaining factors.
The empty product is taken to be~1. Then $\deg P \geq |u|$ and
$$
\deg R = L_j - (a + 1)L_i
 > L_j - |u| - 2L_i
 \geq |v|.
$$
Since $Q \in \{X_i,Y_i\}$, formula~\eqref{eq:cut} gives
$$
\rho_f(\partial_{u,v}(PQR))
 = \rho_f(\partial_{u,1}P)\rho_f(Q)\rho_f(\partial_{1,v}R)
 = 0.
$$
Hence $\rho_f(h) = 0$. Comparing the coefficients of~$z^{2L_i}$ in~\eqref{eq:rho} gives $\pair{h}{f^{2L_i}} = 0$.
Thus~$f^{2L_i} \in I$.
\end{proof}

\begin{lemma}\label{lem:growth}
Let $L = L_{i-1}$, $d = L_i$, $H = (4^i)!$, where $i \geq 1$.
For every natural number~$m$ such that $1 \leq m < N_{i+1}$, we have
\begin{equation}\label{eq:one-degree}
\dim(\mathcal E \cap T_m) \leq 2^{2L+1}H^2(m + 2d).
\end{equation}
\end{lemma}

\begin{proof}
By Lemma~\ref{lem:products}, the space $\mathcal E \cap T_m$ is spanned by the polynomials $\partial_{u,v}X_j$, where $j > i$, $u,v \in \mathcal W$ and~$|u| + m + |v| = L_j$.
Express $X_j$ in terms of $X_i^{N_{i+1}}$ and~$Y_i^{N_{i+1}}$ by Definition~\ref{def:direct}.
Write each product of powers in the form $Z_1\ldots Z_\ell$, where $\ell = L_j/d$ and~$Z_k \in \{X_i,Y_i\}$ for $1 \leq k \leq \ell$.
The relation $Z_k \ne Z_{k+1}$ for $1 \leq k < \ell$ can hold only if $k$ is a multiple of~$N_{i+1}$.

Write the words $u,v$ in the form $u = u'a$, $v = bv'$, where $u',v',a,b \in \mathcal W$, the lengths $|u'|,|v'|$ are multiples of~$d$, and $s = |a| < d$, $t = |b| < d$.
Put $p = |u'|/d$, $q = |v'|/d$, $r = \ell - p - q$.
Then $rd = s + m + t$.
Since $\partial_{u,v} = \partial_{a,b}\partial_{u',v'}$, formula~\eqref{eq:cut} gives
\begin{equation}\label{eq:reduce}
\partial_{u,v}(Z_1\ldots Z_\ell)
 = \pair{Z_1\ldots Z_p}{u'}\pair{Z_{\ell - q + 1}\ldots Z_\ell}{v'}
 \partial_{a,b}(Z_{p+1}\ldots Z_{p+r}).
\end{equation}

For fixed $m,s$, the values $r = \lceil (s + m)/d \rceil$ and~$t = rd - s - m$ are uniquely determined.
The inequalities $s + m \leq d + N_{i+1} - 2 \leq dN_{i+1}$ imply $r \leq N_{i+1}$.
At most one of the numbers $p + 1,\ldots,p + r - 1$ is a multiple of~$N_{i+1}$.
Hence the product $Z_{p+1}\ldots Z_{p+r}$ has the form $X_i^h Y_i^{r - h}$ or $Y_i^h X_i^{r - h}$, where $1 \leq h \leq r$.
For each $s$ there are at most $2r$ such products.
Since $r \leq m/d + 2$, the number of pairs $(s,Z_{p+1}\ldots Z_{p+r})$ does not exceed $2m + 4d$.

Fix a pair $(s,Z_{p+1}\ldots Z_{p+r})$ and put
$$
D = \Span\{\partial_{a,b}(Z_{p+1}\ldots Z_{p+r}) \mid a \in \mathcal W_s,\ b \in \mathcal W_t\}.
$$
If $m < 2L$, then $\dim D \leq \dim T_m = 2^m$.
Let $m \geq 2L$.
Use~\eqref{eq:alternation} to expand the first and last factors of the product $Z_{p+1}\ldots Z_{p+r}$, or the single factor if $r = 1$.
The expansion contains at most~$H^2$ terms.

Put $s' = L\lceil s/L \rceil$, $t' = L\lceil t/L \rceil$.
Since $L \mid d$, the inequalities $s',t' \leq d$ hold, and $s' + t' < s + t + 2L \leq rd$.
Hence each term can be written in the form $AQC$, where $A,C$ are products in~$X_{i-1},Y_{i-1}$ of degrees $s',t'$, respectively, and~$Q \in T_{rd - s' - t'}$ is independent of the choice of the words~$a,b$.
By~\eqref{eq:cut},
$$
\partial_{a,b}(AQC)
 = (\partial_{a,1}A)Q(\partial_{1,b}C)
 \in T_{s' - s} Q T_{t' - t}.
$$
The dimension of $T_{s' - s} Q T_{t' - t}$ does not exceed $2^{s' - s + t' - t} \leq 2^{2L}$. Hence $\dim D \leq H^2 2^{2L}$.
By~\eqref{eq:reduce}, the space $\mathcal E \cap T_m$ is contained in the sum of at most $2m + 4d$ subspaces~$D$, proving~\eqref{eq:one-degree}.
\end{proof}

\begin{theorem}\label{thm:nil}
The algebra $B$ is an infinite-dimensional graded nil algebra generated by the elements $x + I$ and~$y + I$ of degree~1, and $\GKdim B = 2$.
\end{theorem}

\begin{proof}
Formula~\eqref{eq:extract} with $i = 1$ gives $x,y \in \mathcal E$, so $I \cap T_1 = (0)$.
For every $f \in T_{\leq i}$, where $i \geq 1$, Proposition~\ref{prop:nil} gives $(f + I)^{2L_i} = 0$. Since $T_+ = \bigcup_{i \geq 1}T_{\leq i}$, the algebra~$B$ is nil.

For a natural number $M \geq N_2$, choose $i$ such that $N_i \leq M < N_{i+1}$.
In the notation of Lemma~\ref{lem:growth}, formulas~\eqref{eq:dual} and~\eqref{eq:one-degree} give
$$
\gamma_B(M) \leq 2^{2L+1}H^2 M(M + 2d)
 \leq 2^{2L+1}H^2 M^2\bigl(1 + 2(16^i + 1)L\bigr),
$$
since $d = (16^i + 1)N_i L$.
The inequality $L \geq 16^{i-1}$ implies $\ln H \leq i4^i\ln 4 = o(L)$ as $i \to \infty$.
Therefore $\ln\gamma_B(M) \leq 2\ln M + O(L)$.
Since $\ln M \geq iL\ln 2$, formula~\eqref{eq:commonGK} gives $\GKdim B \leq 2$.

Put $M_i = 2N_i L_{i-1}$, where $i \geq 1$. By Lemma~\ref{lem:products},
$$
\ln\gamma_B(M_i) \geq 2\ln N_i
 = 2\ln M_i - 2\ln(2L_{i-1})
 = (2 - o(1))\ln M_i,\quad i \to \infty,
$$
since $\ln N_i = iL_{i-1}\ln 2$. Hence $\GKdim B \geq 2$. Thus $\GKdim B = 2$.
\end{proof}

\section*{Acknowledgements}

The research was carried out within the framework of the Sobolev
Institute of Mathematics state contract (project FWNF-2026-0017).

\noindent Vsevolod Gubarev \\
Sobolev Institute of Mathematics \\
Acad. Koptyug ave. 4, 630090 Novosibirsk, Russia \\
Novosibirsk State University \\
Pirogova str. 1, 630090 Novosibirsk, Russia \\
e-mail: wsewolod89@gmail.com

\end{document}